\documentclass[11pt]{amsart}
\usepackage[margin=1.1in,marginparwidth=1in]{geometry}

\usepackage{amsmath,amssymb,amsthm,amscd}
\usepackage{mathtools}
\usepackage{bbm}

\usepackage{todonotes}
\usepackage{verbatim}

\usepackage{stmaryrd}

\usepackage{graphicx}

\usepackage{tikz}
\usetikzlibrary{arrows,matrix}
\tikzset{arrow/.style={semithick,>=stealth',shorten >=1pt,shorten <=1pt}}

\usepackage{tikz-cd}
\usepackage[all]{xy}

\usepackage{hyperref}
\usepackage[nameinlink, capitalize]{cleveref}

\numberwithin{equation}{section}
\numberwithin{figure}{section}
\numberwithin{table}{section}
\allowdisplaybreaks

\newtheorem{theorem}[subsection]{Theorem}
\newtheorem{proposition}[subsection]{Proposition}

\theoremstyle{definition}

\newcommand{\powser}[1]{[\![#1]\!]}
\newcommand{\Z}{\mathbb{Z}}
\newcommand{\Q}{\mathbb{Q}}
\newcommand{\m}{\mathfrak{m}}

\newcommand{\Tr}{\operatorname{Tr}}

\newcommand{\im}{\operatorname{im}}

\newcommand{\nm}{\operatorname{nm}}
\title{A short proof of Strickland's freeness result}
\author{Nathaniel Stapleton}

\begin{document}

\maketitle

\section{Introduction}

In \cite{ethysym}, Strickland gives an algebro-geometric description of the Morava $E$-cohomology of a symmetric group after taking the quotient by a transfer ideal. This result plays a critical role in modern stable homotopy theory, providing an important connection between the Morava $E$-theories -- which control height $n$ chromatic homotopy theory -- and arithmetic geometry. 

An important step in producing this description is a result showing that the quotient of the $E$-cohomology of a symmetric group by the transfer ideal is a finitely generated free module over the coefficients. In \cite{genstrickland}, Schlank and the author gave an alternative proof of the algebro-geometric description using transchromatic character theory. However, the alternative proof relied on Strickland's freeness result. The purpose of this paper is to give a short proof of the freeness result.

\begin{theorem} \cite[Theorem 8.6]{ethysym}
Let $E$ be a Morava $E$-theory and let $I_{p^k}$ be the ideal in $E^0(B\Sigma_{p^k})$ that is the image of the transfer map along the inclusion $\Sigma_{p^{k-1}}^{\times p} \to \Sigma_{p^k}$. Then the quotient
\[
E^0(B\Sigma_{p^k})/I_{p^k}
\]
is a finitely generated free $E^0$-module.
\end{theorem}

\subsection*{Acknowledgments} It is a pleasure to thank Tobias Barthel and Tomer Schlank for helpful conversations and Usman Hafeez for a careful reading of a draft. The author was supported by NSF Grant DMS-2304781 and a grant from the
Simons Foundation (MP-TSM-00002836, NS).

\subsection*{AI Use} Only human intelligence used for this one.

\section{Tools}

In this section we describe the tools that go into the proof.

\vspace{1ex}

\paragraph{\emph{Morava $E$-theory and Morava $K$-theory}} Let $E = E(\Gamma, \kappa)$ be the Morava $E$-theory associated to the formal group $\Gamma$ over $\kappa$, a perfect field of characteristic $p$. Recall that $E$ is $2$-periodic with $\pi_0E$ canonically isomorphic to the Lubin--Tate ring, which is non-canonically isomorphic to $W(\kappa)\powser{u_1, \ldots, u_{n-1}}$, where $W(\kappa)$ is the ring of $p$-typical Witt vectors of $\kappa$. This is a complete local ring with maximal ideal $\m = (p,u_1, \ldots, u_{n-1})$. Let $K = E/\m$ be the associated $2$-periodic extension of the height $n$ Morava $K$-theory at the prime $p$.

\vspace{1ex}

\paragraph{\emph{Morava $E$-theory of symmetric groups}}

Let $E$ be a height $n$ Morava $E$-theory at the prime $p$. \cite[Proposition 7.2 \& Theorem 7.3]{hkr} implies that $E^*(B\Sigma_m)$ is both even and finitely generated free as an $E^*$-module of rank equal to the number of conjugacy classes of pair-wise commuting $n$-tuples of $p$-power order elements of $\Sigma_m$. \cite[Corollary 3.8]{ethysym} implies that $K^0(B\Sigma_m) \cong K^0 \otimes_{E^0} E^0(B\Sigma_m)$.

\vspace{1ex}

\paragraph{\emph{The transfer ideal}}

Let $\sigma_{i,j} \colon \Sigma_i \times \Sigma_j \to \Sigma_{i+j}$ be the inclusion. Strickland considers the ideal $I_m \subseteq E^0(B\Sigma_m)$ given by
\[
I_m = \im \Big (\bigoplus_{\substack{i+j =m \\ i,j>0}} E^0(B\Sigma_i \times B\Sigma_j) \xrightarrow{\oplus \Tr_{\sigma_{i,j}}} E^0(B\Sigma_m) \Big ),
\]
where $\Tr_{\sigma_{i,j}}$ is the transfer map. \cite[Lemmas 8.10 \& 8.11]{ethysym} imply that when $m \neq p^k$ for some $k$, then $I_m = E^0(B\Sigma_m)$ and that when $m = p^k$ then $I_{p^k}$ is also the image of the transfer along the inclusion $\Sigma_{p^{k-1}}^{p} \subseteq \Sigma_{p^k}$.

\vspace{1ex}

\paragraph{\emph{Ambidexterity}}

The $K(n)$-local vanishing of the Tate construction \cite{greenlees-sadofsky} (see also \cite{duality}) produces a canonical isomorphism
\[
K_0(BG) \xrightarrow{\nm_G} K^0(BG).
\]
This isomorphism takes restriction maps to transfer maps: if $f \colon H \hookrightarrow G$ is an injection then the following diagram commutes
\begin{equation} \label{eq}
\xymatrix{K_0(BH) \ar[r]^{\nm_H} \ar[d]_{K_0(Bf)} & K^0(BH) \ar[d]^{\Tr_f} \\ K_0(BG) \ar[r]^{\nm_G} & K^0(BG).}
\end{equation}

\vspace{1ex}

\paragraph{\emph{Nakayama's lemma}}

Assume $(R,\m)$ is a local ring. One version of Nakayama's lemma says that if $M$ is a finitely generated $R$-module and $a_1, \ldots, a_k \in M$ have the property that their images in $M/\m M$ are a collection of generators, then $a_1, \ldots, a_k$ are generators of $M$.

\section{Freeness of $E^0(B\Sigma_{p^k})/I_{p^k}$}

Let $K_0[\Sigma] =  \bigoplus_{m \geq 0} K_0(B\Sigma_m)$. This is a commutative graded ring with product induced by $K_0(B\sigma_{i,j})$. Let $K^0[\Sigma] = \bigoplus_{m \geq 0} K^0(B\Sigma_m)$. This is a commutative graded ring with product induced by the transfer along $\sigma_{i,j}$. 

\begin{proposition} \label{iso}
Ambidexterity induces a canonical isomorphism of commutative graded rings 
\[
K_0[\Sigma] \cong K^0[\Sigma].
\]
\end{proposition}
\begin{proof}
This follows from \ref{eq} applied to $\sigma_{i,j}$, which gives rise to the products on each side.
\end{proof}

\begin{theorem}
The $E^0$-module $E^0(B\Sigma_{p^k})/I_{p^k}$ is a finitely generated free $E^0$-module.
\end{theorem}
\begin{proof}
In \cite[Proposition 5.1]{ethysym}, Strickland gives a short proof that $K_0[\Sigma]$ is a graded polynomial ring over $\kappa$. This was proven using other methods by Kashiwabara in \cite{Kashiwabara}. 

By Proposition \ref{iso}, $K_0[\Sigma] \cong K^0[\Sigma]$, so $K^0[\Sigma]$ is also a graded polynomial ring. Since
\[
K^0 \otimes_{E^0} E^0[\Sigma] \cong K^0[\Sigma],
\]
Nakayama's lemma implies that $E^0[\Sigma]$ is a graded polynomial ring over $E^0$ with generators in the same degrees as in $K^0[\Sigma]$: we may lift the polynomial generators of $K^0[\Sigma]$ to $E^0[\Sigma]$ and the polynomial subalgebra of $E^0[\Sigma]$ generated by these must be all of $E^0[\Sigma]$.

Now note that $I_m \subseteq E^0(B\Sigma_m)$ is generated by the decomposable degree $m$ monomials in $E^0[\Sigma]$ since the multiplication in $E^0[\Sigma]$ uses the transfer maps in the definition of $I_m$. Thus $E^0(B\Sigma_m)/I_m$ is the free $E^0$-module on the degree $m$ polynomial generators.
\end{proof}
The character theory of \cite{hkr} can be used to see that the rank of $E^0(B\Sigma_{m})/I_{m}$ is equal to the number of subgroups of order $m$ in $(\Q_p/\Z_p)^n$. This is zero when $m$ is not a power of $p$.

\bibliographystyle{amsalpha}
\bibliography{bib}

\end{document}